\documentclass[11pt,a4paper,reqno]{amsart}
\usepackage{mystyle}

\title[Almost disjoint families with no singleton intersections have
Property B]{Almost disjoint families with no singleton intersections
  have Property B}

\author[León]{Jared León}
\email{jared.leon@warwick.ac.uk}
\address{Mathematics Institute and DIMAP, University of Warwick,
  Coventry, United Kingdom}
\thanks{Research supported by the Warwick Mathematics Institute Centre
  for Doctoral Training.}

\hypersetup{pdftitle={Almost disjoint families with no singleton
    intersections have Property B},pdfauthor={Jared León}}

\subjclass{%
  05C15, 
  03E05, 
  05C65
}
  
\begin{document}
\begin{abstract}
  In 1987, Erdős asked the following question. Let $\mathcal A$ be a
  family of countably infinite sets such that the intersection of any
  two distinct members is finite and not a singleton. Is there a
  $2$-colouring of the union of the members of $\mathcal A$ such that
  no member is monochromatic?

  Miller had already proved that the answer is affirmative if the
  sizes of the pairwise intersections are uniformly bounded, even
  without the exclusion of singleton intersections. He also showed
  that finiteness of the pairwise intersections alone does not
  suffice. In 1989, Komjáth conjectured that the answer to Erdős's
  question was negative.

  Very recently, a number of internet users generated a Lean proof
  answering Erdős's question in the affirmative. To the best of our
  knowledge, no manuscript detailing this proof is available.

  In this short note, we give a self-contained and elementary
  presentation of this proof. We also note that the same argument
  allows for finite family members that contain at least two elements.
\end{abstract}

\maketitle

\section{Introduction}

A family $\set{A_i}_{i \in I}$ of subsets of a set $X$ has
\emph{Property B} if there is a $2$-colouring of $X$ such that no
family member $A_i$ is monochromatic. In a list of problems published
in 1987, Erdős~\cite{Erdos87} asked whether every family of countably
infinite sets has Property B provided that all pairwise intersections
are finite and none is a singleton. He attributed the question to
Komjáth, who two years later conjectured that the answer was
negative~\cite{Komjath89}.

In November 2026, an affirmative answer to Erdős's question was
obtained by internet users in the form of an LLM-generated formal
proof in Lean~\cite{erdos602_lean26}. We give a self-contained
exposition of the argument underlying the formal proof. As is already
implicit in the formulation used in that proof, the argument applies
as well to families containing finite members of size at least two.

\begin{theorem}
  \label{thm:main}
  Let $X$ and $I$ be arbitrary sets, and let $\set{A_i}_{i \in I}$ be
  a family of countable subsets of $X$, each containing at least two
  elements. Suppose that, for every $i, j \in I$ with $i \neq j$, the
  set $A_i \cap A_j$ is finite and not a singleton. Then there exists
  a $2$-colouring of the elements of $X$ such that no $A_i$ is
  monochromatic.
\end{theorem}

\subsection*{Related results} We now give some historical context to
this result. Throughout this subsection, $X$ denotes the ground set
and $\mc A$ denotes a family of subsets of $X$, each containing at
least two elements.

\subsubsection*{Families of finite sets}

Erdős and Lovász~\cite{ErdHosLovasz75} observed that the conclusion
of \Cref{thm:main} holds for finite hypergraphs. More recently,
Blázsik and Lemons~\cite{BlazsikLemons26} proved that, if $X$ is
finite and $\mc A$ can be bipartitioned in such a way that no two
edges in the same part intersect in exactly one vertex, then $\mc A$
has Property B. By a compactness argument, this result also holds for
arbitrary $X$ given that every member of $\mc A$ is finite.

If we assume that every member of $\mc A$ is finite and that no two
distinct members intersect in exactly one point, there is a simple
greedy argument to obtain Property B (see Problem 13.33
in~\cite{Lovasz93}). Fix a well-ordering of $X$ and colour its points
one at a time, making sure that no member becomes monochromatic when
its last point is coloured. Suppose for contradiction that neither
colour is available for a point $x$. Then there are two members of
$\mc A$ containing $x$. In one of those members, all points other than
$x$ are red. In the other member, all points other than $x$ are
blue. These two members intersect precisely in $x$, a contradiction.

The difficulty with infinite members of $\mc A$ is that they need not
have a last point. However, Csernák and Soukup~\cite{CsernakSoukup23}
proved that, if every member of $\mc A$ is countably infinite and, for
some positive integers $k$ and $r$, the intersection of any $k$
distinct members of $\mc A$ has size less than $r$, then there is a
well-ordering of $X$ in which every member of $\mc A$ has a last
point. Then, if we also exclude singleton intersections, the greedy
argument mentioned above works for $\mc A$. Furthermore, when
$k \geq 3$, this assumption allows arbitrarily large finite pairwise
intersections, and it even allows infinite pairwise intersections.

\subsubsection*{Countable families}

If $\mc A$ is countable and all of its members are infinite, then we
can obtain Property B with no additional assumption. Indeed, we can
enumerate the members of $\mc A$ and, for each of them in turn, choose
two previously uncoloured points and colour them with opposite
colours. This is a special case of a result of Bernstein (see this
paper of Erdős and Hajnal~\cite{ErdHosHajnal61}). Furthermore, the
finite pairwise intersection assumption can still be omitted even if
there is a finite member in $\mc A$. This is the case since Ahlswede
and Khachatrian~\cite{AhlswedeKhachatrian00} proved a more general
splitting result that implies that if $\mc A$ is countable and no two
distinct members intersect in exactly one point, then $\mc A$ has
Property B.

\subsubsection*{Uniformly bounded intersections} In this and the next
subsubsection, we assume that every member of $\mc A$ is countably
infinite.

We can obtain Property B for $\mc A$ if we assume a uniform finite
bound on the sizes of the pairwise intersections. This follows from a
more general result of Miller~\cite{Miller37}. He proved that, if
there is a positive integer $n$ such that every $n$-element subset of
$X$ is contained in at most countably many members of $\mc A$, then
$\mc A$ has Property B (see the paper of Erdős and
Hajnal~\cite{ErdHosHajnal61}). Indeed, if all the pairwise
intersections have size less than $n$, then every $n$-element subset
of $X$ is contained in at most one member of $\mc A$. Therefore, to
answer Erdős's original question (which requires all family members to
be countably infinite), it is enough to consider the case where, for
every positive integer $n$, some $n$-element subset of $X$ is
contained in uncountably many members of $\mc A$.

We can say considerably more if we keep the assumption that the sizes
of all pairwise intersections are uniformly bounded.
Komjáth~\cite{Komjath84} proved that, under this assumption, $\mc A$
is \emph{essentially disjoint}. That is, it is possible to remove
finitely many points from each member so that the resulting sets are
pairwise disjoint (see~\cite{HajnalJuhaszShelah86}). Therefore, we can
find a $2$-colouring in which every member contains infinitely many
points of each colour, obtaining Property B. However, under the
hypotheses of Erdős's original question, we cannot guarantee that each
member of $\mc A$ contains at least two points of each colour. A
construction showing this is given in~\cite{DavisNotes2026}.

\subsubsection*{The two intersection conditions}

Neither of the two assumptions on pairwise intersections in Erdős's
original question suffices on its own to guarantee Property B.
Indeed, Miller~\cite{Miller37} gave a construction of a family
$\mc A$ with finite pairwise intersections that does not have Property
B. Furthermore, Elekes and Hoffmann~\cite{ElekesHoffmann75} showed
that, for every cardinal $\kappa$, there is such a family whose
chromatic number exceeds $\kappa$.  Komjáth~\cite{Komjath09} later
gave a short proof of this result.

In the other direction, Komjáth~\cite{Komjath89} showed that, even
if $X$ is countably infinite, $\mc A$ can have arbitrarily large
finite chromatic number while any two distinct members are either
disjoint or have infinite intersection. We can construct a family with
this same intersection property and chromatic number $\aleph_0$ by
taking copies of these constructions on pairwise disjoint countably
infinite subsets of $X$ and forming their union.

Komjáth also noticed in~\cite{Komjath89} that this is best
possible. This is because, for arbitrary $X$, if no two distinct
members of $\mc A$ intersect in exactly one point, the chromatic
number of $\mc A$ is at most $\aleph_0$. We can show this by taking a
maximal pairwise disjoint subfamily of $\mc A$ and colouring each of
its members injectively using the same countably infinite set of
colours.  We then colour the remaining points arbitrarily. By
maximality and since there are no singleton intersections, every
member of $\mc A$ intersects some member of this subfamily in at least
two points.  Therefore each member of $\mc A$ contains points of at
least two colours.

\subsubsection*{Origin of the proof}

The proof of \Cref{thm:main} was found through Left to Solve, a
website that allows users to link their LLM subscriptions to automate
attempts to solve open mathematical problems, or reduce them to other
problems. It is unclear how many attempts or reductions were made
before the proof was found. The site lists the GitHub users
\texttt{@Cameron-Lyons}, \texttt{@fyremael} and \texttt{@PetrouilFan}
as contributors to the solution~\cite{erdos602_lean26}. Subsequently,
another user of the site, \texttt{@dumdave-tech}, used an LLM to
produce a Markdown draft of an account of the formal
proof~\cite{dumdave-tech2026}.

\subsection*{Proof sketch}

We build a $2$-colouring of the (possibly uncountable) set $X$ by
incrementally colouring points without ever recolouring them. A
partial $2$-colouring is \emph{good} if every family member $A_i$ that
contains at least one coloured point also contains points of both
colours. This property ensures that, in every extension of this good
partial colouring, $A_i$ cannot be made monochromatic regardless of
how its remaining uncoloured points are coloured. In this case, we say
that $A_i$ is \emph{split}. We will construct a nested sequence of
partial $2$-colourings, each of which will be good. A similar idea is
used in the proof of Hoffmann and Komjáth~\cite{HoffmannKomjath76}
that a family of infinite sets that admits a system of distinct
representatives has Property B. See also the proof of Theorem 4.4
in~\cite{ElekesMatraiSoukup11} for a similar use of partial
edge-colourings of graphs.

We say that a point is \emph{settled} if every family member
containing it is split. It is easy to split new members, since we can
attempt to expand a good partial colouring by taking a member $A_j$
with no coloured points, and colouring any two distinct points of
$A_j$ with different colours. The problem here is that we may lose
goodness and we need to colour more points to recover it. If the newly
split family member $A_j$ does not intersect any other unsplit family
member, then goodness is already maintained. If this is not the case,
however, we need to make sure that unsplit members that contain either
of the two newly coloured points become split, and there could be
uncountably many such members. Furthermore, if we colour additional
points to split these members, we create even more obligations. We
overcome this by temporarily relaxing goodness and, for each newly
coloured point $x$ that is not yet settled, storing ``finite
information'' about a countable set of uncoloured points that, if
coloured with the colour opposite to that of $x$, would settle $x$,
and therefore, split all of the family members containing
$x$. Crucially, it is possible to construct this information because
of the exclusion of singleton intersections. Although colouring all
these points would settle $x$, it is unclear how to provide each newly
coloured point with the finite information needed to settle it
later. Instead, we choose a subset of points whose colouring settles
$x$, but for which colouring any proper subset would fail to do so. We
still, however, have the responsibility of assigning information to
these newly coloured points, and making sure that previously existing
information remains valid by repairing it whenever necessary. It is
possible to repair this information while keeping it finite because of
the finiteness of pairwise intersections between family members.

We give more intuitive details of how this information is constructed
and preserved after \emph{guards} are defined in
\Cref{sec:partial-colourings}.

\subsection*{Paper organisation}

In \Cref{sec:partial-colourings}, we introduce our notation, establish
some basic facts about partial colourings, and formally define the
finite information described in the proof sketch. In
\Cref{sec:dealing-with-newly}, we use the information associated with
a single point to fix the problems caused by colouring it. We then use
this result in \Cref{sec:extend-good-colo} to fix the problems caused
by countably many newly coloured points. This allows us to recover
goodness and prove the main theorem.

\newpage
\section{Partial colourings}
\label{sec:partial-colourings}

We allow countable sets to be finite, and in particular, empty. We use
$\subset$ to denote inclusions that allow equality. For a collection
of sets $C$, we let $\cup C = \bigcup_{S \in C} S$ be the union of the
elements of $C$.

For the remainder of this paper, fix $X$, $I$ and
$\mc A = \set{A_i}_{i \in I}$ as in \Cref{thm:main}. We may assume
without loss of generality that $A_i \neq A_j$ whenever $i \neq j$. We
call the elements of $X$ \emph{points} and sometimes refer to the
members of $\mc A$ simply as family members, or members. We also use
subscripts when naming members of $\mc A$ to emphasise that these are
its elements. From now on, and unless stated otherwise, all the
colourings considered are partial $2$-colourings of $X$, as defined
below.

\begin{definition}
  Assume that $X$, $I$, $\set{A_i}_{i \in I}$ are fixed as above.
  \begin{enumerate}[label=(\textit{\roman*})]
  \item A \emph{colouring $f$ of $X$} (or simply, a \emph{colouring})
    is a pair $(f_r, f_b)$ of disjoint subsets of $X$. For a point
    $x \in X$, if it belongs to $f_r \cup f_b$, we say that $x$ is
    \emph{coloured by $f$}, and \emph{uncoloured by $f$} otherwise. We
    refer to the sets $f_r$, $f_b$ as \emph{red} and \emph{blue}
    respectively, and avoid naming the underlying colouring $f$ if it
    is clear from the context.
  \item Given two colourings $f$ and $g$, we say that $g$
    \emph{extends} $f$, and write $f \leq g$, if $f_r \subset g_r$ and
    $f_b \subset g_b$.
  \item A family member \emph{$A_i$ is split by a colouring $f$} if
    $A_i$ contains a red point and a blue point.
  \item A point \emph{$x \in X$ is settled by a colouring $f$} if
    every family member $A_i$ containing $x$ is split by $f$.
  \item A colouring $f$ is \emph{good} if every coloured point is
    settled by $f$.
  \end{enumerate}
\end{definition}

Our goal is to prove, in
\Cref{lem:not-split-by-good-implies-good-that-splits}, that if a
member $A_i$ is not split by a good colouring, then this colouring can
be extended into a good colouring that splits $A_i$. Once this is
established, proving \Cref{thm:main} becomes a matter of iterating the
process of finding unsplit family members and extending the good
colourings to split them.

We now prove the following straightforward consequences of the above
definitions.
\begin{lemma}
  \label{lem:basic-facts-colourings}
  The following statements hold.
  \begin{enumerate}[label=(\textit{\roman*})]
  \item\label{item:split-settled-preserved-ext} If $f \leq g$ are
    colourings, then family members split by $f$ are also split by
    $g$, and points settled by $f$ are settled by $g$ as well.
  \item\label{item:good-col-Ai-uncoloured} If $f$ is a good colouring
    and $A_i$ is not split by $f$, then no point of $A_i$ is coloured.
  \item\label{item:union-good-is-good} Let $\set{f^{j}}_{j \in C}$ be
    an increasing chain of good colourings. Then the union of this
    chain, that is, the colouring
    $\paren{\bigcup_{j \in C} f^{j}_r, \bigcup_{j \in C} f^{j}_b}$, is
    a good colouring.
  \end{enumerate}
\end{lemma}
\begin{proof}
  For \ref{item:split-settled-preserved-ext}, if $A_i$ is split by
  $f$, then it contains a red and a blue point under $f$. Those points
  retain their colours under $g$ since $f \leq g$, so $A_i$ is split
  by $g$ as well. If a point $x$ is settled by $f$, then every family
  member $A_i$ containing $x$ is split by $f$, and hence by $g$. Thus,
  $x$ is also settled by $g$.

  For \ref{item:good-col-Ai-uncoloured}, take a member $A_i$ that
  contains some point $x$ coloured by $f$. Since $f$ is a good
  colouring, $x$ is settled by $f$. In particular, $A_i$ is split by
  $f$.

  To prove \ref{item:union-good-is-good}, let
  $g = \paren{\bigcup_{j \in C} f^{j}_r, \bigcup_{j \in C}
    f^{j}_b}$. Observe first that $g$ is a colouring. Indeed, if some
  point $x$ is both red and blue, then there are $j, k \in C$ such
  that $x \in f^j_r \cap f^k_b$. Given that the colourings form an
  increasing chain, $f^j \leq f^k$ or $f^k \leq f^j$. Both cases are
  impossible. Now, let $x$ be a point coloured by $g$. We have that
  there is $j \in C$ such that the point $x$ is coloured by
  $f^j$. Given that $x$ is settled by the good colouring $f^j$ and
  $f^j \leq g$, by \ref{item:split-settled-preserved-ext}, $x$ is also
  settled by $g$. Therefore $g$ is good.
\end{proof}

We now make precise how we store useful finite information about not
yet settled points in order to settle them later. For a given point,
this information comes in the form of a finite collection of already
split members.

\begin{definition}[Guards]
  \label{def:guard}
  Let $f$ be a colouring, and let
  $\ell : \mc A \rightarrow \set{r, b}$ be a labelling of the family
  members. Let $x \in X$ be a coloured point. If $x$ is red, a
  \emph{red guard for $x$} is a finite set $G \subset \mc A$ of family
  members that satisfies the following two conditions.
  \begin{enumerate}[label=(\textit{\roman*})]
  \item\label{item:guard-split-only} Every $A_k \in G$ is split and
    $\ell(A_k) = r$.
  \item\label{item:guard-intersect-unsplit-then-uncoloured} For every
    unsplit member $A_i$ containing $x$, there exists $A_k \in G$ such
    that $A_i \cap A_k$ contains an uncoloured point.
  \end{enumerate}
  If $x$ is blue, we define a \emph{blue guard for $x$} analogously.
\end{definition}

Notice that the empty set is a guard for a coloured point $x$ if and
only if $x$ is settled. To give an idea of the usefulness of guards,
suppose that we have a colouring where $x$ is red but is not
settled. Suppose that $x$ is guarded by a red guard
$\set{A_1, A_2, A_3}$, so these members are already split. Consider
the set $U$ of uncoloured points from $A_1 \cup A_2 \cup A_3$. We
have, by the definition of a guard, that every unsplit member
containing $x$ intersects $U$. This is useful because, in order to
settle the red point $x$, we only need to find a subset of $U$ that
intersects every unsplit member containing $x$ and we can then colour
those points blue. Crucially, the set $U$ is countable. Moreover,
since the guard is finite and distinct family members have finite
intersection, every unsplit member containing $x$ has finite
intersection with $U$.  Consequently, even though there may be
uncountably many unsplit members containing $x$, we have reduced the
problem of settling $x$ to finding a transversal of a family of
non-empty finite subsets of a countable set. To see why we need the
labels, observe that colouring points of $U$ blue may destroy some of
the existing blue guards. However, given any blue guard $B$, the
labels ensure that none of $A_1, A_2, A_3$ belongs to $B$. Therefore,
as pairwise intersections are finite, $U \cap \paren{\cup B}$ is
finite. As we will see in \Cref{sec:dealing-with-newly}, this allows
us to repair $B$ by adding only finitely many members. We will end
this section with the following result and continue with the
discussion in \Cref{sec:dealing-with-newly}.

\begin{lemma}
  \label{lem:splits-Ak-unique-coloured-point-is-guard}
  Let $g$ be a colouring, and let
  $\ell : \mc A \rightarrow \set{r, b}$. If a member $A_i$ is split,
  $\ell(A_i) = c$, and $x \in A_i$ is the unique $c$-coloured point of
  $A_i$, then $\set{A_i}$ is a guard for $x$ of colour $c$.
\end{lemma}
\begin{proof}
  Suppose without loss of generality that $A_i$ has a red label, and
  $x$ is its unique red point. We will verify the two conditions for
  $\set{A_i}$ to be a red guard of $x$. Clearly
  \Cref{def:guard}~\ref{item:guard-split-only} is satisfied since
  $A_i$ is split and has a red label.

  To verify
  \Cref{def:guard}~\ref{item:guard-intersect-unsplit-then-uncoloured},
  suppose that $x$ belongs to an unsplit member $A_j$. We will show
  that $A_i \cap A_j$ contains an uncoloured point. Indeed, since
  $A_i$ is split and $A_j$ is not, we have $A_i \neq A_j$. Then, as
  $x \in A_i \cap A_j$, these sets must have at least two points in
  common, one of which, say $y$, is not $x$. However, $y$ cannot be
  red, as $x$ is the only red point in $A_i$. Also, $y$ cannot be blue
  since this would imply that $A_j$ is split, as it contains both red
  and blue points. We then conclude that $y$ is uncoloured by $g$.
\end{proof}

\newpage
\section{Dealing with a newly coloured point}
\label{sec:dealing-with-newly}

We first define a desirable situation where we have a colouring with
points that are not yet settled, but where all those points are
guarded.

\begin{definition}[Admissible pair]
  Let $f \leq g$ be colourings. A pair \emph{$(g, \ell)$}, where
  $\ell : \mc A \rightarrow \set{r, b}$, is \emph{admissible over $f$}
  if the set of points coloured by $g$ but not by $f$ is countable,
  and every such point has a guard of its colour with respect to
  $(g, \ell)$.
\end{definition}

In the process of expanding a good colouring $f$, we will encounter an
admissible pair $(g, \ell)$ over $f$. Clearly, the new colouring $g$
is not necessarily good. The aim of this section is to prove, in
\Cref{lem:settling-one-point}, that we can settle any fixed point $x$
coloured by $g$ but not by $f$, while preserving admissibility over
$f$. In particular, we need to ensure that every point newly coloured
in the process has a guard and that the previously guarded points
remain guarded. We will make use of this tool in
\Cref{sec:extend-good-colo} to settle countably many points and obtain
a new good colouring.

In the example from the last section, we have a red point $x$ with
guard $\set{A_1, A_2, A_3}$ and a set $U$ of uncoloured points from
$A_1 \cup A_2 \cup A_3$. Of course, we could settle $x$ by simply
colouring every point in $U$ blue. The difficulty is to choose which
points of $U$ to colour blue so that we can construct guards for the
newly coloured points and repair the guards of previously coloured
points whenever necessary. To address the first difficulty, we colour
only a minimal transversal. The following definition and result will
only be useful in the proof of \Cref{lem:settling-one-point}.

\begin{definition}[Minimal transversals]
  Let $(T_i)_{i \in H}$ be a family of subsets of a set $U$. A set
  $J \subset U$ is a \emph{transversal} of this family if $J$
  intersects $T_i$ for every $i \in H$. A transversal is
  \emph{minimal} if none of its proper subsets is a transversal.
\end{definition}

Observe that a transversal $J$ is minimal if and only if, for every
$x \in J$, there is $i \in H$ such that $J \cap T_i =
\set{x}$. Indeed, this is the condition that removing any point from
$J$ leaves some element of $(T_i)_{i \in H}$ disjoint from the
resulting set.

\begin{proposition}[Existence of minimal transversals]
  \label{lem:minimal-transversals-exist}
  Every family of non-empty finite subsets of a countable set admits a
  minimal transversal.
\end{proposition}
\begin{proof}
  Let $U$ be a countable set, and let $(T_i)_{i \in H}$ be a family of
  non-empty finite subsets of $U$. In the case where $U$ is finite,
  simply take a transversal of minimum cardinality. Suppose therefore
  that $U$ is countably infinite, and let $x_1, x_2, x_3, \dots$ be
  its elements.

  We construct, by induction, a decreasing sequence of transversals
  $U = J_0 \supset J_1 \supset J_2 \supset \cdots$ by removing one
  point at a time whenever this operation maintains the transversal
  property. Clearly, $J_0 = U$ is a transversal. Fix $n \geq 1$, and
  suppose that we have constructed the transversal $J_{n - 1}$. In the
  case where $J_{n - 1} \setminus \set{x_n}$ is a transversal, denote
  this transversal by $J_n$. Otherwise, let $J_n = J_{n - 1}$. By
  construction, $J_n$ is a transversal.

  Let $J = \bigcap_{n \geq 0} J_n$. We prove that $J$ is a minimal
  transversal. First, observe that for every $i \in H$,
  $J \cap T_i \neq \varnothing$. Indeed, if $J \cap T_i = \varnothing$
  for some $i$, then, as $T_i$ is finite and the sequence
  $(J_n)_{n \geq 0}$ is decreasing, there is $n \geq 0$ such that
  $J_n \cap T_i = \varnothing$, which contradicts the fact that $J_n$
  is a transversal. To prove minimality, let $x_n \in J$. Given that
  $x_n$ was not removed at step $n$, there is $i \in H$ such that
  $J_{n - 1} \cap T_i = \set{x_n}$. Thus, as
  $x_n \in J \subset J_{n - 1}$, we have $J \cap T_i =
  \set{x_n}$. Therefore, $J$ is a minimal transversal.
\end{proof}

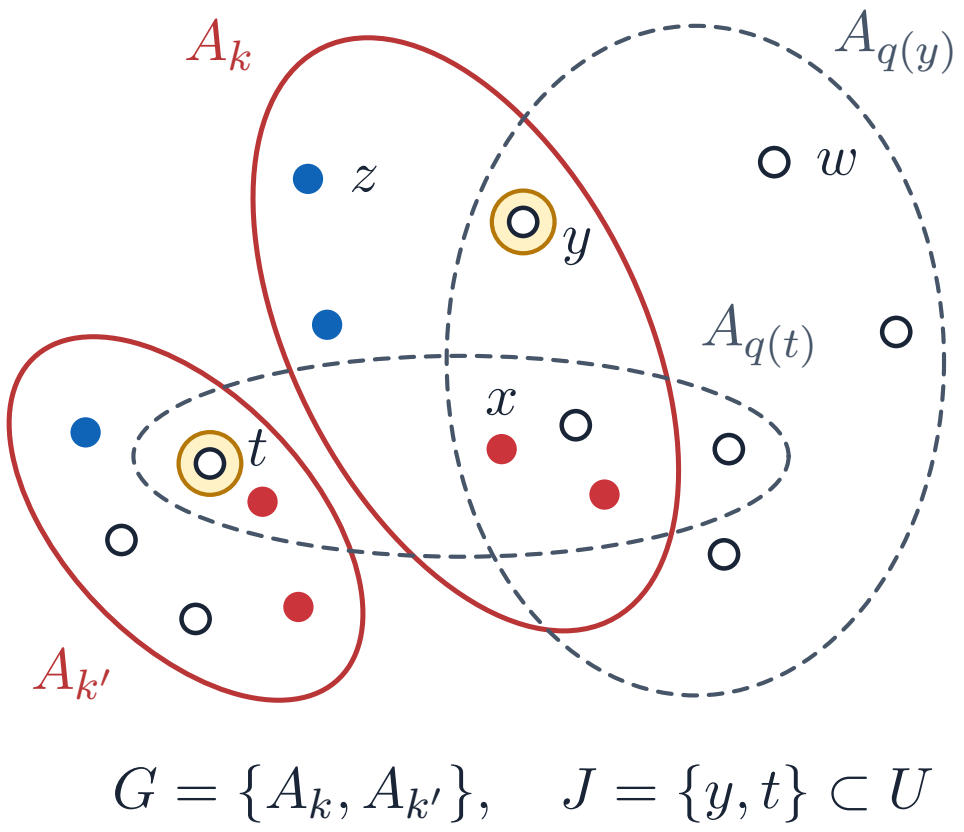
\begin{figure}[htbp]
  \centering
  \begin{subfigure}[b]{0.48\textwidth}
    \centering
    \begin{tikzpicture}[plate]
      \guardpanel{0}{0}
      \node at (220,356) {$G=\{A_k,A_{k'}\},\quad J=\{y,t\}\subset U$};
    \end{tikzpicture}
    \caption{Both $A_{q(t)}$ and $A_{q(y)}$ are unsplit. $G$ is a red
      guard for $x$. We have $|U| = 5$ and
      $|T_{q(y)}| = |T_{q(t)}| = 2$. $J$ is a minimal transversal.}
    \label{fig:settling-before}
  \end{subfigure}
  \hfill
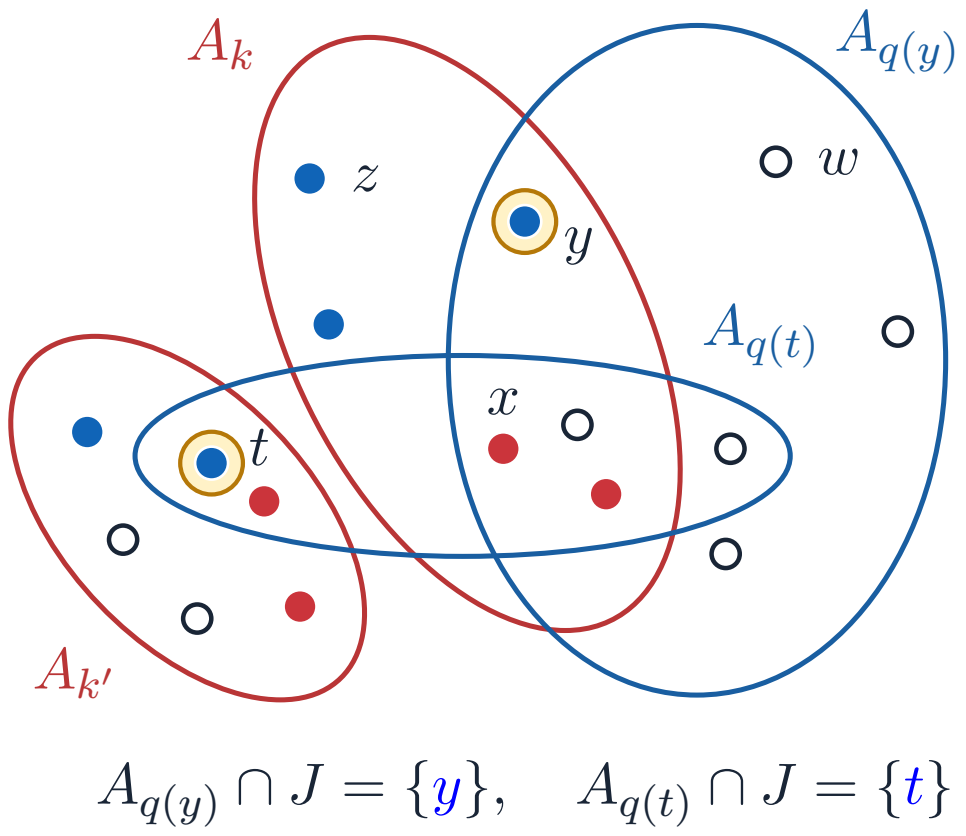
  \begin{subfigure}[b]{0.48\textwidth}
    \centering
    \begin{tikzpicture}[plate]
      \guardpanel{0}{1}
      \node at (220,356) {$A_{q(y)}\cap J=\{\textcolor{blue}{y}\},\quad A_{q(t)}\cap J=\{\textcolor{blue}{t}\}$};
    \end{tikzpicture}
    \caption{The transversal points $y$ and $t$ get coloured blue,
      splitting $A_{q(t)}$ and $A_{q(y)}$, and these sets receive a
      blue label.}
    \label{fig:settling-after}
  \end{subfigure}
  \caption{Settling $x$ and constructing guards for the newly coloured
    points.}
  \label{fig:settling-guarding}
\end{figure}

We are now ready to present the main argument for settling a point. We
use \Cref{fig:settling-guarding,fig:repairing} below to help the
reader visualise the changes.

\newpage
\begin{lemma}[Settling a newly coloured point]
  \label{lem:settling-one-point}
  Let $f$ be a good colouring, let $(g, \ell)$ be admissible over $f$,
  and let $x \in X$ be a point coloured by $g$ but not by $f$. There
  is an admissible pair $(g', \ell')$ over $f$ such that $g \leq g'$
  and the point $x$ is settled by $g'$.
\end{lemma}

\begin{proof}[Proof of \Cref{lem:settling-one-point}]
  The proof has three steps. First, we settle $x$ by colouring the
  points of a minimal transversal. Second, we construct guards for
  these newly coloured points using the minimality of the
  transversal. Third, we repair the existing guards.

  If $x$ is settled by $g$, then the pair $(g, \ell)$ satisfies the
  conclusion of the lemma. Suppose that $x$ is not settled and assume,
  without loss of generality, that $x$ is red under $g$. Given that
  $(g, \ell)$ is admissible, $x$ has a red guard $G$.

  \textit{Settling $x$.} Let $U$ be the set of points in $\cup G$ that
  are uncoloured by $g$. Given that $G$ is finite and every family
  member is countable, $U$ is also countable. Let $H \subset \mc A$ be
  the set of unsplit members that contain $x$. For every member
  $A_i \in H$, let $T_i = A_i \cap U$. By the definition of a guard,
  $T_i$ is non-empty. Also, since every member of the guard is split,
  we have $A_i \not\in G$. Notice that
  $T_i \subset \bigcup_{A_k \in G} \paren{A_k \cap A_i}$, which is
  finite since $G$ is finite and distinct family members have finite
  intersection. Therefore, by \Cref{lem:minimal-transversals-exist},
  the family $\set{T_i}_{A_i \in H}$ admits a minimal transversal
  $J \subset U$ (see \Cref{fig:settling-before}). We now construct the
  colouring $g'$ by taking $g$ and colouring every point in $J$
  blue. Clearly, $g'$ extends $g$. Also, if $A_i$ is a member unsplit
  by $g$ that contains $x$, then, as $A_i \cap J$ is non-empty, $A_i$
  is split by $g'$. Given that every member previously split by $g$
  remains split by $g'$, the point $x$ is settled by $g'$.

  It remains to define a labelling $\ell'$ such that $(g', \ell')$ is
  admissible over $f$. Given that $J \subset U$ is countable, and
  $(g, \ell)$ is admissible over $f$, the set of points coloured by
  $g'$ but not by $f$ is countable. Thus, we only need to provide
  guards for these points.

  \textit{Constructing new guards.} Because $J$ is a minimal
  transversal, for every $y \in J$, there is an index $q(y)$ such that
  $A_{q(y)} \in H$ and $J \cap T_{q(y)} = \set{y}$. Therefore, since
  $J \subset U$, we also have $J \cap A_{q(y)} = \set{y}$. Recall that
  the member $A_{q(y)}$ contains the red point $x$ and is not split by
  $g$, which implies that it contains no blue points under $g$. Then,
  the only blue point of $A_{q(y)}$ under $g'$ is $y$. We now need to
  provide a blue guard for $y$. Define a new labelling $\ell'$ by
  preserving the labels of all members previously split by $g$, and
  labelling every other member blue. More precisely, if $A_i$ is split
  by $g$, let $\ell'(A_i) = \ell(A_i)$, and otherwise let
  $\ell'(A_i) = b$ (see \Cref{fig:settling-after}). Now, for every
  $y \in J$, the member $A_{q(y)}$ is split by $g'$, has a blue label,
  and contains $y$ as its unique blue point. Therefore, by
  \Cref{lem:splits-Ak-unique-coloured-point-is-guard},
  $\set{A_{q(y)}}$ is a blue guard for $y$.

  \begin{figure}[htbp]
    \centering
    \begin{subfigure}[b]{0.48\textwidth}
      \centering
      \begin{tikzpicture}[plate]
        \guardpanel{1}{0}
        \node at (220,346) {$A_i\cap A_j=\{\textcolor{blue}{z},y\}$};
      \end{tikzpicture}
      \caption{Before colouring $y$, $\set{A_j}$ is a blue guard for $z$
        protecting it from the unsplit member $A_i$.}
      \label{fig:repair-before}
    \end{subfigure}
    \hfill
    \begin{subfigure}[b]{0.48\textwidth}
      \centering
      \begin{tikzpicture}[plate]
        \guardpanel{1}{1}
        \node at (220,346) {$A_i\cap A_{q(y)}=\{\textcolor{blue}{y},w\}$};
      \end{tikzpicture}
      \caption{After colouring $y$, $\set{A_j}$ does not protect $z$
        from $A_i$ any longer. However, $\set{A_j, A_{q(y)}}$ does.}
      \label{fig:repair-after}
    \end{subfigure}
    \caption{A guard is lost by colouring $y$ to settle $x$.}
    \label{fig:repairing}
  \end{figure}

  \textit{Repairing guards.} Let $z$ be a point coloured by $g$ but
  not by $f$, and let $B$ be a guard for $z$ with respect to
  $(g, \ell)$. Notice that, since $g'$ extends $g$ and split members
  retain their labels by construction, every member of $B$ is still
  split, and retains its label under $(g', \ell')$. However, some of
  the uncoloured points that make the condition in
  \Cref{def:guard}~\ref{item:guard-intersect-unsplit-then-uncoloured}
  for $B$ possible may have been coloured blue when constructing $g'$
  (see \Cref{fig:repairing}). Therefore, we may have to modify some
  guards to fix this.

  Suppose first that $z$ is red. We claim in this case that $B$
  remains a red guard for $z$ under $(g', \ell')$. To verify the
  condition in
  \Cref{def:guard}~\ref{item:guard-intersect-unsplit-then-uncoloured},
  let $A_i$ be a member that contains $z$ and is not split by
  $g'$. Clearly $A_i$ is not split by $g$ either. Hence, since $B$ is
  a red guard for $z$ under $(g, \ell)$, there is a guard member $A_j$
  and a point $y \in A_i \cap A_j$ that is uncoloured by $g$. Observe
  that $y \not\in J$, as otherwise, $A_i$ contains the red point $z$
  and the blue point $y$ under $g'$, contradicting the assumption that
  $A_i$ is not split by $g'$. Thus, as $y \not\in J$, and only points
  in $J$ were coloured to form $g'$, the point $y \in A_i \cap A_j$
  remains uncoloured under $g'$.

  Suppose now that $z$ is blue. In this case, we may need to add
  elements to $B$. The idea is to add to $B$, for every $A_j \in B$,
  the guards of all newly coloured points of $A_j$ (see
  \Cref{fig:repair-after}). Crucially, there are only finitely many
  such points.

  Given that, under $\ell$, every family member of $B$ has a blue label
  and every member of $G$ has a red label, these sets are
  disjoint. Consider the set $R = J \cap \paren{\cup B}$, and observe
  that it is finite, since
  $R \subset \bigcup_{A_j \in B, A_k \in G} \paren{A_j \cap A_k}$,
  where the right-hand side is a finite union of finite sets. We now
  enlarge $B$ by letting $B' = B \cup \set{A_{q(y)}: y \in R}$, and we
  prove that $B'$ is a blue guard for $z$ with respect to
  $(g', \ell')$. We will verify the two conditions of
  \Cref{def:guard}. Clearly, $B'$ is finite. Also, every family member
  in $B'$ is split and has a blue label. To verify condition
  \ref{item:guard-intersect-unsplit-then-uncoloured}, let $A_i$ be a
  member of $\mc A$ that contains $z$ and is not split by $g'$. As
  before, $A_i$ is also not split by $g$, and, because $B$ is a blue
  guard for $z$ under $(g, \ell)$, there is $A_j \in B$ and a point
  $y \in A_i \cap A_j$ not coloured by $g$. If $y \not\in J$, the
  point $y$ is uncoloured by $g'$ and the second condition is
  satisfied. If $y \in J$, then $y$ was coloured blue when
  constructing $g'$. We have $y \in R$, and $A_{q(y)} \in B'$. Recall
  that $\set{A_{q(y)}}$ is a blue guard for $y$ with respect to
  $(g', \ell')$. Given that $A_i$ contains $y$ and is not split by
  $g'$, there is a point in $A_i \cap A_{q(y)}$ uncoloured by
  $g'$. Thus, $B'$ satisfies condition
  \ref{item:guard-intersect-unsplit-then-uncoloured}, and is a blue
  guard for $z$.

  Therefore, every point coloured by $g'$ but not by $f$ has a guard
  of its own colour. Hence, the pair $(g', \ell')$ is admissible over
  $f$.
\end{proof}

\newpage
\section{Extending a good colouring}
\label{sec:extend-good-colo}

We now use the main result from \Cref{sec:dealing-with-newly} to
settle multiple points from an admissible pair and recover a good
colouring. This will allow us to split one family member at a time and
subsequently prove \Cref{thm:main}.

\begin{lemma}[Extending an admissible pair]
  \label{lem:extend-admissible-pair-to-good-col}
  Let $f$ be a good colouring, and let $(g, \ell)$ be admissible over
  $f$. There is a good colouring $h$ that extends $g$.
\end{lemma}

To prove \Cref{lem:extend-admissible-pair-to-good-col} we should
settle points coloured by $g$, but not by $f$. To achieve this, we
will repeatedly use \Cref{lem:settling-one-point}, which allows us to
settle one point at a time. The main issue is that, each time a point
is settled by invoking \Cref{lem:settling-one-point}, we may need to
colour additional points, some of which may themselves be unsettled.
Notice, however, that since the newly obtained pair, $(g', \ell')$, is
admissible over $f$, the set of newly coloured points, and hence, the
set of newly coloured points that remain unsettled, is
countable. Given any \emph{finite} sequence of unsettled points
coloured by $g$, but not by $f$, we can use
\Cref{lem:settling-one-point} finitely many times to settle all of
them. This allows us to use a standard diagonalisation argument to
ensure that every point we colour will eventually be settled after
finitely many steps.

\begin{proof}[Proof of~\Cref{lem:extend-admissible-pair-to-good-col}]
  Let $f$ be a good colouring, and let $(g, \ell)$ be admissible over
  $f$. We will construct a sequence of admissible pairs
  $\paren{g^n, \ell^n}_{n \geq 0}$ over $f$ such that
  $f \leq g = g^0 \leq g^1 \leq g^2 \leq \cdots$. Throughout this
  construction, we will keep track of the newly coloured points at
  each step. More precisely, let $X_0$ be the set of points coloured
  by $g$ but not by $f$, and, for every integer $n \geq 1$, once $g^n$
  is constructed, let $X_n$ be the set of points coloured by $g^n$ but
  not by $g^{n - 1}$. Given that each pair $(g^n, \ell^n)$ is
  admissible over $f$, the set $X_n$ is countable, and we enumerate
  its elements as $x_{n, 0}, x_{n, 1}, x_{n, 2}, \dots$, where, if
  $X_n$ is finite, we simply omit the missing terms in the remainder
  of the proof.

  Let $(g^0, \ell^0) = (g, \ell)$. Now, fix $n \geq 0$, and suppose
  that we have already constructed $(g^i, \ell^i)$ for every
  $0 \leq i \leq n$. Hence, the sets $X_0, \dots, X_n$ are already
  defined. We will now construct $(g^{n + 1}, \ell^{n + 1})$ by
  settling the at most $n + 1$ points
  $x_{0, n}, x_{1, n-1}, \dots, x_{n-1, 1}, x_{n, 0}$. Given that
  these points belong to $X_0 \cup \cdots \cup X_n$, they are coloured
  by $g^n$, but not by $f$. We then settle these points one at a time
  by repeatedly applying \Cref{lem:settling-one-point}, skipping those
  points that are already settled. Since being settled is preserved
  under extensions by
  \Cref{lem:basic-facts-colourings}~\ref{item:split-settled-preserved-ext},
  we obtain an admissible pair $(g^{n + 1}, \ell^{n + 1})$ over $f$
  such that $g^n \leq g^{n + 1}$ and all of the points
  $x_{0, n}, x_{1, n-1}, \dots, x_{n-1, 1}, x_{n, 0}$ are settled by
  $g^{n + 1}$.

  The key property of this construction is that, for all integers
  $i, j \geq 0$ for which $x_{i, j}$ is defined, the point $x_{i, j}$
  is settled by $g^{i + j + 1}$.

  Finally, let
  $h = \paren{\bigcup_{n \geq 0} g^n_r, \bigcup_{n \geq 0}
    g^n_b}$. Given that the colourings $\paren{g^n}_{n \geq 0}$ form
  an increasing sequence, $h$ is a colouring extending $g$. To show
  that $h$ is good, let $x$ be a point coloured by $h$. If $x$ is
  coloured by $f$, $x$ is settled by $f$, and thus by
  \Cref{lem:basic-facts-colourings}~\ref{item:split-settled-preserved-ext},
  $x$ is settled by $h$. Otherwise, let $i \geq 0$ be the smallest
  integer such that $x$ is coloured by $g^i$. We then have that $x$
  belongs to $X_i$, and thus, $x = x_{i, j}$ for some $j \geq 0$. By
  construction, $x$ is settled by $g^{i + j + 1}$, and hence by
  $h$. Therefore, we conclude that every point coloured by $h$ is
  settled by $h$, as desired.
\end{proof}

We can now prove the main colouring extension result, which we will
use in the transfinite construction in the proof of \Cref{thm:main}.

\begin{lemma}[Extending a good colouring]
  \label{lem:not-split-by-good-implies-good-that-splits}
  Let $f$ be a good colouring, and suppose that $A_i$ is not split by
  $f$. There is a good colouring $h$ extending $f$ that splits $A_i$.
\end{lemma}
\begin{proof}
  By
  \Cref{lem:basic-facts-colourings}~\ref{item:good-col-Ai-uncoloured},
  no point of $A_i$ is coloured by $f$. Our aim is to first split
  $A_i$ by colouring only two of its points. We will choose these
  points so that the resulting colouring $g$ is either good or admits
  a labelling $\ell$ for which $(g, \ell)$ is admissible over $f$, so
  that we can apply \Cref{lem:extend-admissible-pair-to-good-col}. We
  distinguish two cases.

  Suppose first that $A_i$ intersects another unsplit family member
  $A_j$. By
  \Cref{lem:basic-facts-colourings}~\ref{item:good-col-Ai-uncoloured},
  no point of $A_j$ is coloured by $f$ either. Given that no two
  distinct members of $\mc A$ intersect in exactly one point, we can
  choose distinct points $x, y \in A_i \cap A_j$. We construct a new
  colouring $g$ by taking $f$ and colouring the previously uncoloured
  points $x$ and $y$ red and blue respectively. We also define a
  labelling $\ell$ of the members of $\mc A$ by labelling $A_i$ red
  and every other member blue, i.e., $\ell(A_i) = r$ and
  $\ell(A_s) = b$ for every $A_s \in \mc A \setminus
  \set{A_i}$. Clearly $g$ splits both $A_i$ and $A_j$. Moreover, $A_i$
  has a red label and has $x$ as its unique red point under $g$. Then,
  by \Cref{lem:splits-Ak-unique-coloured-point-is-guard}, $\set{A_i}$
  is a red guard for $x$. Similarly, $\set{A_j}$ is a blue guard for
  $y$. Given that $f \leq g$, that $x$ and $y$ are the only points
  coloured by $g$ but not by $f$, and that each of these points has a
  guard of its colour, namely $\set{A_i}$ and $\set{A_j}$, we conclude
  that $(g, \ell)$ is admissible over $f$. We then invoke
  \Cref{lem:extend-admissible-pair-to-good-col} to conclude that there
  is a good colouring $h$ that extends $g$, and consequently
  $f$. Since $g$ splits $A_i$, and by
  \Cref{lem:basic-facts-colourings}~\ref{item:split-settled-preserved-ext},
  splitting is preserved under extension, the good colouring $h$ also
  splits $A_i$, which completes the proof in this case.

  Suppose now that $A_i$ does not intersect any other unsplit member
  of $\mc A$. In this case, as each member has at least two points, we
  choose any two distinct points $x, y \in A_i$. As in the previous
  case, we now construct a colouring $g$ by taking $f$ and colouring
  $x$ red and $y$ blue. In this case, however, we claim that $g$ is
  already a good colouring. By
  \Cref{lem:basic-facts-colourings}~\ref{item:split-settled-preserved-ext},
  every point that is settled by $f$ is also settled by $g$, so it
  remains to show that $x$ and $y$ are settled by $g$. Clearly $A_i$
  is split by $g$. Additionally, if a different member $A_j$ contains
  either $x$ or $y$, then $A_j$ intersects $A_i$ and thus, by the
  assumption of this case, $A_j$ is split by $f$, and therefore, by
  $g$. Thus, both $x$ and $y$ are settled by $g$, and therefore, $g$
  is a good colouring extending $f$ that splits $A_i$, as desired.
\end{proof}

We are now ready to prove the main theorem by iterating
\Cref{lem:not-split-by-good-implies-good-that-splits}.

\begin{proof}[Proof of \Cref{thm:main}]
  Let $\kappa = |I|$. We use the Axiom of Choice to fix a
  well-ordering of $I$ of order type $\kappa$, where for each ordinal
  $\alpha < \kappa$, we let $i_\alpha$ be the $\alpha$-th element of
  $I$ in this well-ordering. We will construct, by transfinite
  induction, an increasing sequence
  $(f^{\alpha})_{\alpha \leq \kappa}$ of good colourings such that,
  for every $\alpha \leq \kappa$, the colouring $f^{\alpha}$ splits
  $A_{i_{\beta}}$ for every $\beta < \alpha$.

  Let $f^0 = (\varnothing, \varnothing)$, which is clearly a good
  colouring and trivially satisfies the above property. Next, take
  $\alpha < \kappa$, and suppose that $f^{\alpha}$ is a good colouring
  with the desired property. If $A_{i_\alpha}$ is split by
  $f^{\alpha}$, let $f^{\alpha + 1} = f^{\alpha}$. If $A_{i_\alpha}$
  is not split by $f^{\alpha}$, by
  \Cref{lem:not-split-by-good-implies-good-that-splits}, there is a
  good colouring extending $f^{\alpha}$, which we denote by
  $f^{\alpha + 1}$, that splits $A_{i_\alpha}$. In either case, since
  splitting is preserved by extension, the colouring $f^{\alpha + 1}$
  splits $A_{i_\beta}$ for every $\beta < \alpha + 1$.

  For the limit step, take a limit ordinal $\lambda \leq \kappa$, and
  suppose that we have already constructed an increasing sequence of
  good colourings $(f^{\alpha})_{\alpha < \lambda}$ satisfying the
  desired property. Define
  $f^{\lambda} = \paren{\bigcup_{\alpha < \lambda} f^\alpha_r,
    \bigcup_{\alpha < \lambda} f^\alpha_b}$. By
  \Cref{lem:basic-facts-colourings}~\ref{item:union-good-is-good},
  $f^\lambda$ is a good colouring. Also, clearly $f^\lambda$ extends
  $f^\alpha$ for every $\alpha < \lambda$. Furthermore, for a fixed
  $\beta < \lambda$ we have $\beta + 1 < \lambda$, and by the
  induction hypothesis, the member $A_{i_\beta}$ is split by
  $f^{\beta + 1}$, and consequently, by $f^\lambda$.

  Thus, there exists a good colouring $f^\kappa$ that splits every
  member of the family $\mc A$. Finally, to extend $f^\kappa$ into a
  total $2$-colouring of $X$, colour the uncoloured points
  arbitrarily.
\end{proof}

\section*{Acknowledgments}

The author would like to thank Oleg Pikhurko for his useful comments
on this paper.

\section*{AI use declaration}

No AI tool was used to write this manuscript. The author used ChatGPT
to understand the proof contained in the Lean certificate found online
\cite{erdos602_lean26}, and to conduct a literature
review. \Cref{fig:settling-guarding,fig:repairing} were generated with
Gemini.

\bibliographystyle{custom-plainurl} 
\bibliography{references}

\end{document}